\documentclass[11pt]{article}
\usepackage{authblk}
\usepackage{verbatim}

\usepackage{graphicx}%,subfigure% Required for inserting images
\usepackage{subcaption}
\usepackage{xcolor}
\usepackage{enumerate}
\usepackage{amsmath}
\usepackage{calligra}
\usepackage{stackengine}
\usepackage{amssymb}
\usepackage{geometry}
\usepackage{float}
\usepackage{booktabs}
\usepackage{multirow}
\usepackage{multicol}
\usepackage{pdflscape}
\usepackage{bm}
\usepackage{commath}
\usepackage{mathrsfs}
\usepackage{amsthm}
\usepackage[round, sort&compress]{natbib}
\usepackage{natbib}
\setcitestyle{authoryear,open={(},close={)}}
\usepackage[noend]{algpseudocode}[1]
\usepackage{algorithmicx}
\usepackage{algorithm}
\usepackage{fontspec}

\algrenewcommand\algorithmicrequire{\textbf{Input:}}
\algrenewcommand\algorithmicensure{\textbf{Output:}}

\makeatletter
\renewcommand{\Procedure}[2]{%
  \csname ALG@cmd@\ALG@L @Procedure\endcsname{#1}{#2}%
  \def\jayden@currentfunction{#1}%
}
\renewcommand{\Function}[2]{%
  \csname ALG@cmd@\ALG@L @Function\endcsname{#1}{#2}%
  \def\jayden@currentfunction{#1}%
}
\newcommand{\funclabel}[1]{%
  \@bsphack
  \protected@write\@auxout{}{%
    \string\newlabel{#1}{{\textsc{\jayden@currentfunction}}{\thepage}}%
  }%
  \@esphack
}
\makeatother

\usepackage[textsize=tiny]{todonotes}

\newtheorem{theorem}{Theorem}[section] % Numbered within sections

\newcommand{\R}{\mathbb{R}}

\newcommand{\bigO}{\mathcal{O}}

\DeclareMathOperator{\OPT}{OPT}

\newtheorem{lemma}[theorem]{Lemma}     % Shares numbering with theorems

\newtheorem{assumption}[theorem]{Assumption}
\newtheorem{remark}[theorem]{Remark}

\theoremstyle{definition}

\newtheorem{example}[theorem]{Example}

\newcommand{\mkc}{\textsc{mkc}}

\theoremstyle{theorem}
\newtheorem*{mkc-problem}{Multidimensional knapsack cover problem with one continuous variable per dimension \rm{(\mkc)}}{\bf}{\rm}
\newcommand{\p}{\textsc{p}}
\newcommand{\pone}{\textsc{p}\textsubscript{1}}

\usepackage[noend]{algpseudocode} % no "end" keywords to match the screenshot
\usepackage{microtype}

\title{A Combinatorial Branch-and-Bound Algorithm for Bilevel Mixed-Integer Packing Problems with Interdiction Constraints and Nonlinear Objectives}

\author[1]{Kobe Grobben}
\author[1,2]{Phablo F.~S. Moura}
\author[1]{Hande Yaman}

\affil[1]{Research Center for Operations Research \& Statistics, KU Leuven, Belgium}
\affil[2]{Institute of Computing, University of Campinas, Brazil}

\begin{document}
\maketitle
\begin{abstract}
We design a combinatorial branch-and-bound algorithm for a general class of bilevel mixed-integer packing problems with interdiction constraints. The upper-level decision maker interdicts items subject to a packing constraint to minimize the follower's optimal value, while the follower solves a mixed-integer packing problem involving binary selection decisions, bounded continuous variables and a nonlinear objective function. The proposed branch-and-bound algorithm efficiently solves the follower's optimization problem under certain conditions on the curvature of the nonlinear objective function and computes strong lower bounds by means of a relaxation that reformulates the bilevel problem as a $2n$-stage sequential decision process.
Computational experiments demonstrate the effectiveness of the proposed combinatorial algorithm. 
For linear objective functions, where comparisons with existing methods are possible, the algorithm outperforms general-purpose bilevel solvers on all $650$ instances and scales to problems with up to $300$ items, whereas competing general-purpose methods are effectively limited to instances with approximately $50$ items. Additional experiments on quadratic and logarithmic objective functions demonstrate that the proposed algorithm is computationally effective in the nonlinear setting.
\end{abstract}

\section{Introduction}
\label{sec:introduction}

Interdiction problems constitute an important class of bilevel optimization problems in which an upper-level decision maker restricts access to resources available to a lower-level decision maker. Typically, the upper-level decision maker, referred to as the leader, seeks to minimize the maximum value attained by the lower-level decision maker, referred to as the follower, by disabling a subset of resources subject to a limited interdiction budget.

We study a class of bilevel mixed-integer packing problems with interdiction constraints and nonlinear lower-level objective functions. The leader selects a subset of items to interdict, subject to a packing constraint, with the objective of minimizing the follower's optimal value. Given the interdiction decisions, the follower solves a mixed-integer packing problem over the remaining items, deciding which items to activate and determining their utilization levels. Each activated item contributes a fixed term and a potentially nonlinear function of its continuous utilization level to the follower's objective.

Let $n$ be a positive integer, $\ell,c \in \mathbb{Z}_\ge^n$, $w \in \mathbb{Z}_>^n$, and $C^U,C^L \in \mathbb{Z}_\ge$, with $c_i \geq \ell_i$ for all $i \in [n]$ and $C^U < \sum_{i \in [n]} w_i$, where $[a]:=\{1,2,\ldots,a\}$ for any positive integer $a$. We use $[a_1,a_2]$ to denote the set $\{ a_1, \ldots, a_2\}$ with $a_1 \le a_2$ and $[a_1,a_2] = \emptyset$ when $a_1 > a_2$. Given a vector $x \in \R^n$ and a set $S \subseteq [n]$, let $x(S):=\sum_{i \in S}x_i$. For each item $i \in [n]$, $f_i \in \mathbb{R}$ denotes its fixed objective contribution, while $v_i:\{0\}\cup[\ell_i,c_i]\rightarrow\mathbb{R}$ denotes its variable contribution function, with $v_i(0)=0$, such that $v_i(y_i)$ represents the total variable contribution obtained from operating item $i$ at level $y_i$. This paper considers the following problem, denoted by~\p:
\begin{align}
    \min_{\mathcal{X} \in \mathcal{U}}
    \max_{(y,z) \in \mathcal{L}(\mathcal{X})}
    \left(
    \sum_{i \in [n]} v_i(y_i)
    + \sum_{i \in [n]} f_i z_i
    \right),
    \label{eq:obj}
\end{align}
where
\begin{align}
    \mathcal{U}
    &= \left\{
    \mathcal{X} \subseteq [n]:
    w(\mathcal{X}) \leq C^U
    \right\},\\
    \mathcal{L}(\mathcal{X})
    &= \left\{
    (y,z) \in \R^n \times \{0,1\}^n:
    \sum_{i \in [n]} y_i \leq C^L,\;
    \ell_i z_i \leq y_i \leq c_i z_i,\;
    z_i=0\;\forall i \in \mathcal{X}
    \right\}.
\end{align}

Here, $\mathcal{U}$ defines the feasible interdiction decisions of the leader, who selects a subset $\mathcal{X}$ of items subject to the upper-level capacity $C^U$. Given $\mathcal{X}\in\mathcal{U}$, the follower selects which non-interdicted items to activate, represented by the binary variables $z_i$, and determines their operating levels $y_i$ subject to the lower-level capacity $C^L$. An activated item must operate within $[\ell_i,c_i]$, whereas an inactive or interdicted item has $y_i=0$. For notational convenience, we define $p(y,z)=\sum_{i\in[n]}v_i(y_i) +\sum_{i\in[n]}f_i z_i$.

A solution $(\mathcal{X},y,z)$ is bilevel feasible if $\mathcal{X}\in\mathcal{U}$ and
$(y,z)\in\arg\max\{p(\hat y,\hat z):(\hat y,\hat z)\in\mathcal{L}(\mathcal{X})\}$. A bilevel feasible solution is optimal if it minimizes~\eqref{eq:obj} over all bilevel feasible solutions.

Both the fixed contribution $f_i$ and the variable contribution $v_i(y_i)$ may be negative, representing, for example, fixed start-up costs, operating costs, or penalties associated with a particular activity level. The classical linear fixed-charge objective is recovered when $v_i(y_i)=g_i y_i$ for some $g_i\in\mathbb{R}$. Furthermore, when $\ell_i=c_i$ and $v_i(y_i)=g_i y_i$ for all $i\in[n]$, the follower's problem reduces to a classical knapsack problem. Thus, the considered formulation generalizes the bilevel knapsack interdiction problem by allowing bounded continuous operating levels, fixed objective contributions, and nonlinear variable contributions.

The proposed solution approach relies on the existence of an optimal lower-level solution at an extreme point of the feasible region. In the min-max setting of~\p, this property is guaranteed when the following assumptions hold:
\begin{assumption}\label{ass:main} For each $i \in [n]$:
\begin{itemize}
    \item the function $v_i(\cdot)$ is convex, continuous and finite-valued on $[\ell_i,c_i]$.
    \item an evaluation oracle computes $v_i(y_i)$ in polynomial time for any $y_i \in [\ell_i,c_i]$ required by the algorithms.
\end{itemize} 
\end{assumption}

Under Assumption~\ref{ass:main}, Bauer's maximum principle guarantees the existence of an optimal lower-level solution at an extreme point of the feasible region~\citep{bauerMinimalstellenFunktionenUnd1958}. In Section~\ref{sec:Piecewise}, we discuss how the proposed approach can be extended to piecewise-defined contribution functions that do not necessarily satisfy the curvature conditions globally. Finally, the upper-level interdiction weights are assumed to be strictly positive, since an item with zero interdiction weight can always be interdicted and may therefore be removed during preprocessing.

The considered problem is motivated by interdiction settings in which resource utilization involves both a discrete activation decision and a continuous operating decision~\citep{hochbaumAnalysisFlowProblem1989,cornuejolsComparisonHeuristicsRelaxations1991a,belvauxModellingPracticalLotSizing2001}. While many interdiction models in the literature consider purely binary follower decisions, practical applications may require deciding not only whether a resource is activated but also to what extent it is utilized. For instance, activating a transportation route, production facility, or other resource may require a fixed setup effort, while its subsequent utilization can vary continuously within prescribed bounds. Moreover, the contribution of each resource may depend nonlinearly on its utilization level, reflecting economies of scale, diminishing returns, quantity discounts, congestion effects, or other decision-dependent economic phenomena. Such characteristics arise in several interdiction settings, particularly in military defense~\citep{wood2010bilevel} and security applications~\citep{atamturkSuccessiveQuadraticUpperBounding2019}. In smuggling interdiction, authorities disable transportation routes, while smugglers decide which remaining routes to activate and how much contraband to transport~\citep{sullivanSecuringBorderAsymmetric2014,KOSMAS2023832}. Similarly, in cybersecurity, defenders patch vulnerabilities while attackers allocate resources to exploit the remaining ones~\citep{NANDI2016118}. In supply chain interdiction, facility disruptions affect subsequent production and utilization decisions~\citep{ARAS2026902}. Across these applications, resource activation may involve fixed costs, while the benefits of continuous utilization may vary nonlinearly. These characteristics motivate the mixed-integer decision structure and nonlinear objective functions considered in~\p. For a broader survey of network interdiction problems and their applications, we refer to~\citet{SMITH2020797}.

From an algorithmic perspective, the considered problem belongs to the broader class of bilevel mixed-integer programs, which generalize integer programming to hierarchical decision problems in which the feasible and optimal decisions of one decision maker depend on the response of another. Solving a general bilevel integer program is known to be $\Sigma_2^p$-complete~\citep{denegre2011interdiction}. Even verifying bilevel feasibility can be computationally challenging, since evaluating the follower's optimal response involves solving an NP-hard optimization problem. Despite this complexity, several general-purpose exact algorithms have been developed. \citet{fischettiNewGeneralPurposeAlgorithm2017} propose a general-purpose method for bilevel programs with linear objectives and constraints, allowing both continuous and discrete variables at each level. Their approach combines novel classes of valid inequalities with an efficient bilevel-specific preprocessing procedure, although continuous upper-level variables cannot appear in the lower-level problem. \citet{tahernejadBranchandcutAlgorithmMixed2020} develop a general branch-and-cut framework for mixed-integer bilevel optimization and introduce the open-source solver MibS.

Within bilevel optimization, interdiction problems form a prominent class for which specialized algorithms have been developed to exploit the underlying combinatorial structure. One of the most extensively studied examples is the bilevel knapsack problem with interdiction constraints, in which both decision levels are modeled as 0--1 knapsack problems. \citet{capraraBilevelKnapsackInterdiction2016} introduce an enumeration-based approach designed to identify high-quality and often optimal solutions early in the search, after which the remaining computational effort is devoted primarily to proving optimality. Their method incorporates specialized cutting planes and solves instances with up to $100$ binary variables. \citet{dellacroceExactApproachBilevel2020} propose an exact algorithm based on strong lower bounds derived from structural properties of optimal classical knapsack solutions. Their approach solves uncorrelated instances with up to $500$ binary variables and correlated instances with up to $100$ variables. The current state-of-the-art exact algorithm for the bilevel knapsack problem is the combinatorial branch-and-bound method of~\citet{weningerFastCombinatorialAlgorithm2025}. Its performance is driven by a dynamic programming procedure that computes particularly strong lower bounds by processing the items through a sequential relaxation of the original bilevel problem. The method solves instances containing up to $10,000$ binary variables. The same general branch-and-bound philosophy is used by~\citet{weningerInterdictionMinimumSpanning2025} for interdiction problems involving minimum spanning trees and, more generally, matroid bases, where problem-specific dynamic programs are again used to guide the search.

The scalability of these specialized approaches illustrates the benefits of exploiting the combinatorial structure of the follower's problem. General-purpose bilevel solvers provide greater modeling flexibility within linear bilevel programming but do not exploit the specific combinatorial structure of these interdiction problems, resulting in substantially lower computational scalability. Moreover, the considered general-purpose methods are designed for linear objective functions and therefore cannot directly solve the nonlinear problems studied here. This creates a gap between highly scalable algorithms for specific binary models and more flexible general-purpose methods whose computational applicability is limited.

To address this gap, we extend the combinatorial branch-and-bound framework of~\citet{weningerFastCombinatorialAlgorithm2025} to the bilevel mixed-integer packing problem defined above. Under the stated curvature assumptions, the extreme-point structure of optimal lower-level solutions is preserved, allowing the combinatorial approach to accommodate nonlinear objective contributions. We exploit this structure to develop dynamic programming procedures for solving the follower's problem and computing strong lower bounds within the branch-and-bound algorithm.

The main contributions of this paper are summarized as follows.
\begin{enumerate}
    \item We establish structural properties of optimal lower-level solutions, showing that suitable curvature conditions preserve the extreme-point structure required by the proposed combinatorial solution approach.

    \item We design dynamic programming procedures for solving the nonlinear mixed-integer lower-level problem and computing valid lower bounds within a branch-and-bound algorithm. The lower-bound procedure solves a relaxation obtained by reformulating the bilevel problem as a $2n$-stage sequential decision process in which the items are processed online.

    \item We propose a stronger lower-bound variant that considers the upper-level decisions associated with pairs of consecutive items simultaneously. This relaxation can substantially reduce the number of explored branch-and-bound subproblems, although its higher evaluation cost is beneficial primarily when the size of the search tree is the dominant computational bottleneck.

    \item We conduct an extensive computational study. The linear objective is used for the main comparison because it is the only considered setting for which directly comparable general-purpose solvers are available. On the resulting $650$ instances, the proposed branch-and-bound algorithm outperforms the competing general-purpose bilevel solvers on all instances and solves nearly all tested problems containing up to $300$ items, whereas the general-purpose methods are effectively limited to instances with approximately $50$ items. Additional experiments with quadratic and logarithmic objective functions demonstrate that the proposed algorithm is computationally effective in the nonlinear setting. The source code of our implementations, the dataset, and the computational results are publicly available at \texttt{https://github.com/kobegrob/Bilevel-BnB}.
\end{enumerate}

The remainder of the paper is organized as follows. Section~\ref{BnB} derives the structural properties of optimal lower-level solutions and presents the combinatorial branch-and-bound algorithm, including the dynamic programming procedures used to solve the follower's problem. Section~\ref{BT} focuses on computing lower bounds for the bilevel problem. Section~\ref{sec:Piecewise} discusses piecewise-defined variable contribution functions. Section~\ref{linear} specializes the algorithm to linear objective functions and discusses the computational speedups obtained in this setting. Section~\ref{Comp. Results} reports the computational study, comprising comparisons with general-purpose bilevel solvers for the linear special case and additional experiments with nonlinear objective functions. Finally, Section~\ref{Conclusion} summarizes the main findings and outlines directions for future research.

\section{A branch-and-bound approach} \label{BnB}
The combinatorial branch-and-bound algorithm is based on the algorithm of~\cite{weningerFastCombinatorialAlgorithm2025}. In the following, the discussion primarily highlights the novel contributions of the proposed approach, whereas components inherited 
from their work are described only briefly for completeness.

At a high level, the procedure follows a standard depth-first branch-and-bound scheme. The primary strength of the approach lies in the use of a strong lower bound, introduced in Section~\ref{BT}, which significantly reduces the size of the search space. Before presenting the algorithm, we first formalize the notion of a subproblem. A subproblem $(\mathcal{X},i)$ consists of some $i \in [n+1]$ and set of items $\mathcal{X} \subseteq [i - 1]$ such that $\mathcal{X} \in \mathcal{U}$.

This definition implies that the ordering of items determines the sequence in which decisions are made in computing the lower bound. Although any ordering is valid, preliminary computational experiments indicated that ordering items by their adjusted contributions yields favorable performance. Each item $i \in [n]$ is assigned an adjusted profit 
$\rho_i = {(f_i + v_i (\Psi_i))}/{\Psi_i}$ with $\Psi_i \in \arg\max_{y \in [\max \{1, \ell_i\},c_i]} {(f_i + v_i(y))}/{y}$. Throughout the paper, we assume that the items are ordered such that
\(
\rho_1 \ge \rho_2 \ge \ldots \ge \rho_n, 
\)
with ties broken arbitrarily. The profit $\rho_i$ can be interpreted as a normalized profit per expected unit of resource consumption. Ordering the items by decreasing $\rho_i$ prioritizes those that are expected to provide the greatest profit relative to their anticipated resource usage, allowing the algorithm to consider the most promising items for the lower level first. 

As in~\cite{weningerFastCombinatorialAlgorithm2025}, the defined subproblems correspond to the subproblems of the branch-and-bound tree. The root problem is given by $(\emptyset, 1)$ and any subproblem $(\mathcal{X}, n+1)$ with $\mathcal{X} \in \mathcal{U}$ is a leaf. For each non-leaf subproblem $(\mathcal{X}, i)$, the algorithm generates a child problem $(\mathcal{X}, i+1)$ corresponding to the exclusion of item $i$ from the upper-level solution. If $\mathcal{X} \cup \{i\} \in \mathcal{U}$, an additional child $(\mathcal{X} \cup \{i\}, i+1)$ is created, representing the inclusion of item $i$ in the upper-level solution. Whenever a leaf node is reached, the lower-level problem is solved to optimality. If the resulting solution improves upon the incumbent, the upper bound and the incumbent are updated accordingly. At each subproblem, a bound test (see Section~\ref{BT}) is performed, comparing the upper bound given by the incumbent solution with the computed lower bound to determine whether the subproblem can be pruned.

\subsection{Solving the lower level problem} \label{LL}
Whenever a leaf node is reached, the corresponding lower-level problem must be solved to optimality. 
This problem is a mixed-integer linear program, hereafter denoted by~\pone, where $\bar{\mathcal{X}} =[n]\setminus \mathcal{X}$ is the set of non-interdicted items.
\begin{comment}
    \begin{align}
        \max  \;\;  &  \sum_{i\in \bar{\mathcal{X}}} v_{i} (y_i)+ \sum_{i \in \bar{\mathcal{X}}} f_i z_i  &\\
    \text{s.t.}\;\; &  \sum_{i \in \bar{\mathcal{X}}} y_{i} \le C^L  & \label{demand}  \\
                & \ell_{i} z_i \le y_{i} \le c_{i} z_i & \forall i \in \bar{\mathcal{X}} \\
                & z_i \in \{0,1\} & \forall i \in \bar{\mathcal{X}}. \label{Integer}
\end{align}
\end{comment}
\citet{grobbenCoveringPackingMixedinteger2025}~characterize the optimal solutions of the linear case of~\pone, in which $v_i(y_i) = g_i y_i$ for every $i \in \bar{\mathcal{X}}$.  
% Theorem~\ref{thm:nice-optimal}, 
The next theorem, which is an extension of Theorem 2.2 of~\citeauthor{grobbenCoveringPackingMixedinteger2025}, characterizes the optimal solutions of~\pone, notably, the result remains valid even when $f$ and $v(\cdot)$ may take negative values. Define $m = |[n] \setminus \mathcal{X}|$.
\begin{theorem} \label{thm:nice-optimal}
    Let $I$ be an instance of~\pone.
    Then $I$ admits an optimal solution 
    $(y,z) \in \R^m \times \{0,1\}^m$ such that
    \[
        \left|\left\{i \in \bar{\mathcal{X}} :
        \ell_i z_i < y_i < c_i z_i\right\}\right| \le 1.
    \]
\end{theorem}
Although~\cite{grobbenCoveringPackingMixedinteger2025}~consider~\pone~as a minimization problem with covering constraints and a linear objective and therefore does not state the proof explicitly, the same reasoning applies here with only minor modifications. The proof is therefore omitted. 

Since all problem parameters are integer-valued, every extreme point optimal solution satisfies $y \in \mathbb{Z}^{n}$. Consequently, the variables $y$ can be treated as integer variables.

Using Theorem~\ref{thm:nice-optimal}, one can design a DP for~\pone~as follows.
Let $s^{}_\mathcal{X}(i,C,b)$ denote the maximum profit obtainable by selecting lower-level items from $[i]\backslash \mathcal{X}$, given remaining capacity $C$, where the binary state variable $b$ indicates whether a fractional item has already been selected $(b=1)$ or whether one may still be selected among the first $i$ items $(b=0)$. For example, when $b = 0$ and $i \not\in \mathcal{X}$, the recursion considers two possibilities. First, item $i$ can be selected as the fractional item, in which case its quantity $y \in [\ell_i + 1, c_i - 1]$ is optimized and the state variable is updated to $b = 1$, indicating that no further fractional item can be selected. Alternatively, item $i$ is not selected as the fractional item, in which case it can either be excluded or selected at its lower or upper bound. The maximum profit over these possibilities determines the value of $s^{}_\mathcal{X}(i,C,0)$. The recursion is defined as follows, where $i \in [n]$, $C \in [0,C^L] $ and $b \in \{0,1\}$:
\[ 
s^{}_\mathcal{X}(i,C,b) = 
\begin{cases}
-\infty & \text{ if $C < 0$,}\\
0 & \text{ else if $i = 0$,}\\
s^{}_\mathcal{X}(i - 1,C,b) & \text{ else if $i \in \mathcal{X}$,} \\
\max \Bigg\{s^{}_\mathcal{X}(i - 1,C, b), s^{}_\mathcal{X}(i - 1,C - c_i ,b) + f_i + v_i (c_i)\Bigg\} & \text{ else if $\ell_i = c_i$,}\\
\max \Bigg\{s^{}_\mathcal{X}(i - 1,C, 0), s^{}_\mathcal{X}(i - 1,C - c_i ,0) + f_i + v_i (c_i),  & \text{ else if $b = 0$,}\\
\phantom{\max \Bigg\{} s^{}_\mathcal{X}(i - 1,C - \ell_i , 0) + f_i + v_i (\ell_i), &  \\
\phantom{\max \Bigg\{} \max_{y \in [\ell_i + 1, c_i - 1]} \{s^{}_\mathcal{X}(i - 1,C - y, 1) + f_i + v_i (y)\} \Bigg\} &  \\
\max \Bigg\{s^{}_\mathcal{X}(i - 1,C, 1), s^{}_\mathcal{X}(i - 1,C - \ell_i, 1) + f_i + v_i (\ell_i), & \\
\phantom{\max \Bigg\{} s^{}_\mathcal{X}(i - 1,C - c_i ,1) + f_i + v_i (c_i) \Bigg\} & \text{otherwise.}
\end{cases}\]
In the worst case, this value must be evaluated for all $i\in [n]$, $C \in [0,C^L]$ and $b \in \{0,1\}$, resulting in $\bigO(n C^L)$ states. For most states, the number of transitions is constant. However, in the worst case, up to $c_i - \ell_i$ transitions must be considered, which can be as large as $\bigO(C^L)$. Consequently, the overall time complexity of computing $s^{}_\mathcal{X}(n,C^L,\cdot)$ is $\bigO(n (C^L)^2)$. The special case $\ell_i=c_i$ is treated separately to avoid redundant computations. When performing the bound computation for the parent subproblem $(\mathcal{X},i)$, the table $s_{\mathcal{X}}(i-1,C,b)$ is already available. Hence, computing all values $s_{\mathcal{X}}(i,C,b)$ for a fixed $i$ requires $\bigO((C^L)^2)$ time.

Note that when all $f_i$ are negative and all $v_i (y_i) = g_i y_i$ are positive or zero, problem~\pone~reduces to a knapsack problem with setups. This special case has been studied extensively in the literature, where several DP approaches have been proposed. For instance, \cite{mclayAlgorithmsBoundedSetup2007} present three pseudo-polynomial DP algorithms for the knapsack problem with setups with running times $\bigO(n C^L), \bigO(n C^L)$ and $ \bigO(n \min\{C^L, U\})$ where $U$ is an upper bound on the objective function value. Furthermore, \citet{pferschyImprovedDynamicProgramming2018} propose a dynamic programming algorithm with running time $\bigO(n f^{\max})$, where $f^{\max} = \max_{i \in [n]} f_i$. This algorithm is also pseudo-polynomial and performs well in practice for the 0–1 knapsack problem with setups. \citet{grobbenCoveringPackingMixedinteger2025} develop a pseudo-polynomial time algorithm with running time $\bigO(n f^{\max})$ for the more general problem~\pone. Although some of these approaches achieve attractive theoretical running times, we adopt the presented DP formulation because it applies to arbitrary $v,f \in \mathbb{R}^n$.

\subsection{Initial upper bound} \label{Greedy}
A strong initial upper bound can significantly reduce the size of the branch-and-bound tree. To obtain such a bound, we introduce a constructive heuristic that decomposes the problem into its upper-level and lower-level components, which are solved sequentially.
The upper-level problem is formulated as a 0–1 knapsack problem where the profits are equal to $\rho_i \Psi_i$ for all $i \in [n]$ as defined in the beginning of Section~\ref{BnB}. Note that this allows the upper-level knapsack problem to prioritize items based on both their total contribution and their anticipated usage in the lower-level problem. 
The resulting 0–1 knapsack problem is solved using the Bellman recursion: 
\[ 
\delta(i,c) = 
\begin{cases}
0 & \text{ if $i = 0$,}\\
\delta(i - 1,c) & \text{ else if  $w_i > c$,} \\
\max \{\delta(i - 1,c), \delta(i - 1,c - w_i) + \rho_i \Psi_i \} & \text{ otherwise.} 
\end{cases}\]
This procedure yields a feasible solution for the upper level problem $\mathcal{X}$. Given $\mathcal{X}$, the lower-level value $s^{}_\mathcal{X}(n, C^L, 0)$ is then computed as described in Section~\ref{LL}. This procedure leads to a feasible solution of the problem and its objective function value is used as the first upper bound. 
 
\section{Lower bound computation} \label{BT}

This section describes how the lower bound for subproblem $(\mathcal{X},i)$ is computed. This is done in three steps, considering all $c^U \in [0,C^U]$ and $c^L \in [0,C^L]$: 

\begin{comment}
    the bound test which is used to prune subproblems $(\mathcal{X}, i)$ that cannot yield a solution better than the current incumbent. The effectiveness of this test, and in particular the tightness of the lower bound, is one of the main factors influencing the overall performance of the algorithm. As in standard branch-and-bound methods, the test proceeds as follows. For a given subproblem $(\mathcal{X}, i)$, we compute a lower bound on the best achievable profit over all its leaf nodes. If this bound is greater than or equal to $a^*$, the value of the incumbent solution, then no leaf node of $(\mathcal{X}, i)$ can improve upon $a^*$. Consequently, the subproblem $(\mathcal{X}, i)$ can be safely pruned.
\end{comment}

\begin{enumerate}[(i)]
    \item Solve \pone~to optimality on the item set $[i-1] \setminus \mathcal{X}$ with capacity $c^L$. We denote the resulting value by $\OPT (\pone ([i-1] \setminus \mathcal{X}, c^L))$. \label{bound1}
    \item Compute a lower bound for the bilevel packing problem on items $[i,n]$,
    denoted by \(\omega(i, c^U, c^L, b)\). This function represents a lower bound on the bilevel problem restricted to items \([i,n]\), with upper-level capacity \(c^U\), lower-level capacity \(c^L\) and $b \in \{0,1\}$ indicating whether there already is an item with a value strictly between its bounds. \label{bound2}
    \item Combine \eqref{bound1} and \eqref{bound2} to obtain a lower bound for the leaf nodes of subproblem \((\mathcal{X}, i)\). \label{bound3}
\end{enumerate}
Formally, the function $\omega$ must satisfy: 
\[
\omega(i,c^U, c^L, 0) \le \min \left\{ \OPT (\pone ([i, n] \setminus \mathcal{X}', c^L)): \mathcal{X}' \subseteq [i, n], w(\mathcal{X}') \le c^U\right\}.
%\sum_{j \in \mathcal{X}'} w_j \le c^U\right\}
\]
We next show
% , based on Lemma 2 of~\cite{weningerFastCombinatorialAlgorithm2025}, 
 how to combine \eqref{bound1} and \eqref{bound2} to obtain \eqref{bound3}, which provides a valid lower bound for all leaf nodes of subproblem $(\mathcal{X}, i)$.
\begin{lemma} \label{2.3}
    Let $(\mathcal{X}, i)$ be a subproblem.
    %and $w(\mathcal{X}) = \sum_{i \in \mathcal{X}} w_i$. 
    For all $c \in [0, C^L]$,
    \[
    \OPT (\pone ([i-1] \setminus \mathcal{X}, c)) + \omega(i,C^U - w(\mathcal{X}), C^L - c, 0)
    \]
    \[
    \le \min \left\{ p(y', z'): (\mathcal{X}', y', z') ~\text{is feasible for~\p~and}~ \mathcal{X}' \cap [1, i-1] = \mathcal{X}\right\}.
    \]
\end{lemma} 
The proof follows similar arguments to those of Lemma~2 
of~\cite{weningerFastCombinatorialAlgorithm2025}, with slight modifications to account for fractional items and potentially negative profits. Let $\mathcal{X}'$ be a feasible extension of $\mathcal{X}$ and define 
$\mathcal{X}'' = \mathcal{X}' \cap [i,n]$, such that 
$w(\mathcal{X}'') \le C^U - w(\mathcal{X})$.
Combining an optimal solution of $\pone([i-1]\setminus\mathcal{X},c)$ with an optimal solution 
of $\pone([i,n]\setminus\mathcal{X}'',C^L-c)$ yields a 
feasible follower response to $\mathcal{X}'$. Although the resulting solution may contain two fractional 
items, this does not affect its feasibility, as 
Theorem~\ref{thm:nice-optimal} only establishes the existence of an optimal solution with at most one fractional item. Consequently, the sum of the two optimal objective values provides a lower bound on the optimal follower objective value associated with $\mathcal{X}'$, regardless of whether some profits are negative.

Observe that the resulting bound permits up to two items to take values strictly between their respective lower and upper bounds: one item in $[i-1]$ and one in $[i,n]$. A tighter bound could be obtained by explicitly determining in which of the two sets the fractional item occurs. Preliminary computational experiments, however, indicate that the additional computational effort required to make this distinction does not lead to a sufficient improvement in the bound.

To compute $\omega$, we design a DP procedure that exploits Theorem~\ref{thm:nice-optimal}, analogously to the approach used in Section~\ref{LL}. Let $\omega(i, c^U, c^L, b)$ denote the minimum objective function value of the relaxed lower-level problem attainable by interdicting items from $[i,n]$, given remaining upper-level and lower-level capacities $c^U$ and $c^L$, respectively. The binary state variable $b$ indicates whether a fractional item has already been selected $(b=1)$ or not $(b=0)$. For example, when $b=0$, the recursion first considers
whether item $i$ is interdicted or not. If item $i$ is interdicted,
the remaining upper-level capacity is reduced by $w_i$ and the item
is excluded from the lower-level problem. Otherwise, the lower-level
problem considers the maximum profit obtained by either excluding
item $i$, selecting it at its lower or upper bound, or selecting it
at an intermediate quantity $y\in[\ell_i+1,c_i-1]$.
In the latter case, the state variable is updated to $b=1$,
indicating that no further item can be selected at an intermediate
quantity. The minimum over the two interdiction decisions determines
the value of $\omega(i,c^U,c^L,0)$. The DP recursion is defined as follows, for $i \in [n]$, $c^U \in [0, C^U] $, $c^L \in [0,C^L]$ and $b \in \{0,1\}$:
\[\omega(i, c^U, c^L, b) =\]
\[ 
\begin{cases}
\infty & \text{ if $c^U < 0$,}\\
-\infty & \text{ else if $c^L < 0$,} \\
0 & \text{ else if $i > n$,} \\
\min \Bigg\{ \omega(i + 1, c^U - w_i, c^L, b), \max \bigg\{\omega(i + 1, c^U, c^L, b), & \text{ else if $\ell_i = c_i$,}\\
\phantom{\min \Bigg\{} \omega(i + 1, c^U, c^L - c_i, b) + f_i + v_i (c_i) \bigg\} \Bigg\} &   \\
\min \Bigg\{ \omega(i + 1, c^U - w_i, c^L, 0), \max \bigg\{\omega(i + 1, c^U, c^L, 0), & \text{ else if $b = 0$,}\\
\phantom{\min \Bigg\{} \omega(i + 1, c^U, c^L - c_i, 0) + f_i + v_i (c_i),  &   \\
\phantom{\min \Bigg\{} \omega(i + 1, c^U, c^L - \ell_i, 0) + f_i + v_i (\ell_i),  &   \\
\phantom{\min \Bigg\{} \max_{y \in [\ell_i + 1, c_i - 1]} \left\{\omega(i + 1, c^U, c^L - y, 1) + f_i + v_i (y)\right\} \bigg\} \Bigg\} & \\
\min \Bigg\{ \omega(i + 1, c^U - w_i, c^L, 1), & \text{ otherwise.} \\

\phantom{\min \Bigg\{}\max \big\{\omega(i + 1, c^U, c^L, 1), \omega(i + 1, c^U, c^L - \ell_i, 1) + f_i + v_i (\ell_i),  &  \\
\phantom{\min \Bigg\{ \max \big\{} \omega(i + 1, c^U, c^L - c_i, 1) + f_i + v_i (c_i) \big\} \Bigg\}  &

\end{cases}\]
In the worst case, the DP must be evaluated for all $i \in [n]$, $c^U \in [0, C^U]$, $c^L \in [0, C^L]$ and $b \in \{0,1\}$, resulting in $\bigO(n C^U C^L)$ states. In the worst case, up to $c_i - \ell_i$ transitions must be considered for a state, which can be as large as $\bigO(C^L)$. Consequently, the overall time complexity is $\bigO(n C^U (C^L)^2)$.
 
This approach appears to solve the bilevel interdiction problem exactly. However, it in fact constitutes a relaxation: the upper level is assumed to know exactly how the lower level will respond when an item is not interdicted. In other words, the bilevel structure is relaxed to a $2n$-level problem where the items are processed in an online fashion \citep{weningerFastCombinatorialAlgorithm2025}.

A major drawback of this approach is its memory requirement. Storing all DP states explicitly becomes infeasible as $n$, $C^U$ and $C^L$ grow. Moreover, a large fraction of these states is never reached in practice. Therefore, states are not precomputed but generated on demand.
 
Finally, we show a theorem which implies that $\omega$ provides a valid lower bound for the bilevel packing problem. 
\begin{theorem} \label{LB_theorem}
    For all $i \in [n], c^U \ge 0$ and $c^L \ge 0$, 
    \[
    \omega(i, c^U, c^L, 0) \le \min_{\mathcal{X} \subseteq [i,n]: w(\mathcal{X}) \le c^U} \OPT (\pone ([i,n] \setminus \mathcal{X}, c^L)).
    \]
\end{theorem}
To proof Theorem~\ref{LB_theorem}, we need the following intermediate results.

Given a set $\mathcal{X} \subseteq [n]$ of interdicted items, we use $\omega_{\mathcal{X}}$, 
which is a modification of $\omega$ where $\mathcal{X}$ is fixed such that, for the case $i \le n$, $c^U \ge 0$, $c^L \ge 0$ and $b \in \{0,1\}$, the minimization over the two possible decisions for item $i \in [n]$ is replaced by a fixed decision determined by whether $i \in \mathcal{X}$.
\begin{lemma} \label{help_lem}
    For all $i \in [n], \mathcal{X} \subseteq [i,n], c^U \ge w(\mathcal{X})$ and $c^L \ge 0$, 
    \[
    \omega^{}_\mathcal{X}(i, c^U, c^L, 0) = \OPT (\pone ([i,n]\setminus \mathcal{X}, c^L)).
    \]
\end{lemma}
\begin{proof}{Proof of Lemma~\ref{help_lem}.}
\noindent Since $c^U \geq w(\mathcal{X})$, the upper-level capacity cannot become negative during the expansion of $\omega_{\mathcal{X}}(i,c^U,c^L,b)$. Consequently, the upper-level capacity constraint is redundant, and we have $\omega_{\mathcal{X}}(i,c^U,c^L,b) = \omega_{\mathcal{X}}(i,\infty,c^L,b)$. Consider lower level problem~\pone~with modified variable profits $v'(y)$, fixed profits $f'$, and lower and upper bounds $\ell'$ and $c'$, respectively. These parameters coincide with the original ones for all items $j \notin \mathcal{X}$, while for each $j \in \mathcal{X}$, we set $v'_j(y_j) = f'_j = c'_j = \ell'_j = 0.$ Using these modified parameters, the recursion defining
$\omega_{\mathcal{X}}(i,\infty,c^L,b)$ can be simplified by implicitly excluding all items in $\mathcal{X}$, thereby eliminating the need to handle interdicted items separately:
\[ 
\omega_\mathcal{X}(i, \infty, c^L, b) = 
\begin{cases}
-\infty & \text{ if $c^L < 0$,}\\
0 & \text{else if $i > n$,}\\
\max \Bigg\{\omega_\mathcal{X}(i + 1, \infty, c^L, b), \omega_\mathcal{X}(i + 1, \infty, c^L - c'_i, b) + f'_i + v'_i (c'_i) \Bigg\} & \text{else if $\ell'_i = c'_i$,}\\
\max \Bigg\{\omega_\mathcal{X}(i + 1, \infty, c^L, 0), \omega_\mathcal{X}(i + 1, \infty, c^L - \ell'_i, 0) + f'_i + v'_i (\ell'_i), & \text{else if $b = 0$,}\\
\phantom{\max \Bigg\{} \omega_\mathcal{X}(i + 1, \infty, c^L - c'_i, 0) + f'_i + v'_i (c'_i), &  \\
\phantom{\max \Bigg\{} \max_{y \in [\ell'_i + 1, c'_i - 1]} \{\omega_\mathcal{X}(i + 1, \infty, c^L - y, 1) + f'_i + v'_i (y)\} \Bigg\} &  \\
\max \Bigg\{\omega_\mathcal{X}(i+1, \infty, c^L, 1), \omega_\mathcal{X}(i + 1, \infty, c^L - \ell'_i, 1) + f'_i + v'_i (\ell'_i) , & \text{otherwise.} \\
\phantom{\max \Bigg\{} \omega_\mathcal{X}(i + 1, \infty, c^L - c'_i, 1) + f'_i + v'_i (c'_i) \Bigg\}
\end{cases}\]
    The recursion defining $\omega_{\mathcal{X}}(i,\infty,c^L,0)$ is equivalent to the DP algorithm introduced in Section~\ref{LL} for solving~\pone, applied to items $[i,n]$ with capacity $c^L$, modified variable and fixed profits $v'(y)$ and $f'$, and modified bounds $c'$ and $\ell'$. Since these modifications effectively exclude all items in $\mathcal{X}$, the resulting problem is equivalent to $\pone([i,n]\setminus\mathcal{X},c^L)$.
\end{proof}
 
Recall that the recursion defining $\omega$ in Section~\ref{BT}, 
for $i \le n$, $c^U \ge 0$, $c^L \ge 0$ and $b \in \{0,1\}$, 
can be written as
\[
    \omega(i,c^U,c^L,b) =
    \min \left\{
        \omega(i+1,c^U-w_i,c^L,b),
        \Phi(i,c^U,c^L,b)
    \right\},
\]
where $\Phi(i,c^U,c^L,b)$ corresponds to the case in which item $i$ is not interdicted. Explicitly, if $\ell_i = c_i$, then
\[
\Phi(i, c^U, c^L, b) = \max\bigl\{ \omega(i+1, c^U, c^L, b),\; \omega(i+1, c^U, c^L - c_i, b) + f_i + v_i(c_i) \bigr\};
\]
else, if $b = 0$, then
\begin{align*}
\Phi(i, c^U, c^L, 0) = \max\Bigl\{ & \omega(i+1, c^U, c^L, 0),\; \omega(i+1, c^U, c^L - \ell_i, 0) + f_i + v_i(\ell_i),\\
& \omega(i+1, c^U, c^L - c_i, 0) + f_i + v_i(c_i),\\
& \max_{y \in [\ell_i + 1, c_i - 1]} \bigl\{ \omega(i+1, c^U, c^L - y, 1) + f_i + v_i(y) \bigr\} \Bigr\};
\end{align*}
otherwise (that is, $\ell_i \ne c_i$ and $b = 1$),
\begin{align*}
\Phi(i, c^U, c^L, 1) = \max\bigl\{ & \omega(i+1, c^U, c^L, 1),\; \omega(i+1, c^U, c^L - \ell_i, 1) + f_i + v_i(\ell_i),\\
& \omega(i+1, c^U, c^L - c_i, 1) + f_i + v_i(c_i) \bigr\}.
\end{align*}
Every expression inside these maxima is of the form
\begin{equation}\label{eq:follower-terms}
\omega(i+1, c^U, c^L - q, b') + \kappa,
\qquad q \in \{0\} \cup [\ell_i, c_i],\ b' \in \{0,1\},
\end{equation}
where $\kappa \in \mathbb{R}$ does not depend on $\omega$: $\kappa = 0$ for the term $\omega(i+1, c^U, c^L, b')$ in which item $i$ is skipped, and $\kappa = f_i + v_i(q)$ for every term in which item $i$ is selected at level $q$ (note that $q = \ell_i = 0$ is possible).
For a fixed set $\mathcal{X} \subseteq [n]$ of interdicted items, the function $\omega_{\mathcal{X}}$ has the same base cases as $\omega$ (namely $\infty$ if $c^U < 0$, else $-\infty$ if $c^L < 0$, else $0$ if $i > n$) and otherwise satisfies
\[
\omega_{\mathcal{X}}(i, c^U, c^L, b) =
\begin{cases}
\omega_{\mathcal{X}}(i+1, c^U - w_i, c^L, b) & \text{if } i \in \mathcal{X},\\
\Phi_{\mathcal{X}}(i, c^U, c^L, b) & \text{if } i \notin \mathcal{X},
\end{cases}
\]
where $\Phi_{\mathcal{X}}$ is obtained from $\Phi$ by replacing every occurrence of $\omega$ by $\omega_{\mathcal{X}}$.

\begin{lemma}\label{lem:omega-le-omegaX}
For every $\mathcal{X} \subseteq [n]$, $i \in [n+1]$, $b \in \{0,1\}$ and all integers $c^U, c^L$,
\[
\omega(i, c^U, c^L, b) \le \omega_{\mathcal{X}}(i, c^U, c^L, b).
\]
\end{lemma}

\proof{Proof of Lemma~\ref{lem:omega-le-omegaX}.}
Fix $\mathcal{X} \subseteq [n]$. We proceed by backward induction on $i$, from $n+1$ to $1$.

For every $i \in [n+1]$, if $c^U < 0$, $c^L < 0$ or $i = n+1$, then $\omega$ and $\omega_{\mathcal{X}}$ take the value of the same (first applicable) base case, so the claim holds with equality. In particular, the claim holds for $i = n+1$ and all integers $c^U, c^L$ and in the inductive step it remains to consider $c^U \ge 0$ and $c^L \ge 0$.

Now let $i \in [n]$, $c^U \ge 0$ and $c^L \ge 0$, and assume that the claim holds for $i+1$, for both values of $b$ and for all integers $c^U, c^L$.
\begin{itemize}
\item If $i \in \mathcal{X}$, then
\begin{align*}
\omega(i, c^U, c^L, b) &\le \omega(i+1, c^U - w_i, c^L, b)\\
&\le \omega_{\mathcal{X}}(i+1, c^U - w_i, c^L, b) = \omega_{\mathcal{X}}(i, c^U, c^L, b),
\end{align*}
where the first inequality holds because $\omega(i, c^U, c^L, b)$ is the minimum of two terms, one of which is $\omega(i+1, c^U - w_i, c^L, b)$, and the second inequality is the induction hypothesis (note that $c^U - w_i$ may be negative).
\item If $i \notin \mathcal{X}$, then $\omega(i, c^U, c^L, b) \le \Phi(i, c^U, c^L, b)$, again because $\omega(i, c^U, c^L, b)$ is a minimum over two terms. By~\eqref{eq:follower-terms}, $\Phi(i, c^U, c^L, b)$ is a maximum of expressions $\omega(i+1, c^U, c^L - q, b') + \kappa$, and $\omega_{\mathcal{X}}(i, c^U, c^L, b) = \Phi_{\mathcal{X}}(i, c^U, c^L, b)$ is the same maximum with each such expression replaced by $\omega_{\mathcal{X}}(i+1, c^U, c^L - q, b') + \kappa$. By the induction hypothesis, which applies also when $c^L - q < 0$, each expression is bounded from above by its counterpart. Since adding a constant and taking a maximum preserve inequalities,
\[
\omega(i, c^U, c^L, b) \le \Phi(i, c^U, c^L, b) \le \Phi_{\mathcal{X}}(i, c^U, c^L, b) = \omega_{\mathcal{X}}(i, c^U, c^L, b).
\]
\end{itemize}
This completes the induction.
\endproof

\proof{Proof of Theorem~\ref{LB_theorem}.}
Let $i \in [n]$ and let $c^U \ge 0$ and $c^L \ge 0$ be integers, and let $\mathcal{X} \subseteq [i, n]$ with $w(\mathcal{X}) \le c^U$. By Lemma~\ref{lem:omega-le-omegaX} and Lemma~\ref{help_lem},
\[
\omega(i, c^U, c^L, 0) \le \omega_{\mathcal{X}}(i, c^U, c^L, 0) = \OPT\bigl(\pone([i, n] \setminus \mathcal{X}, c^L)\bigr).
\]
Since $\mathcal{X}$ was arbitrary, taking the minimum over all $\mathcal{X} \subseteq [i, n]$ with $w(\mathcal{X}) \le c^U$ (a nonempty family, as it contains $\emptyset$) yields
\[
\omega(i, c^U, c^L, 0) \le \min_{\mathcal{X} \subseteq [i, n] :\, w(\mathcal{X}) \le c^U} \OPT\bigl(\pone([i, n] \setminus \mathcal{X}, c^L)\bigr).
\]
\endproof

In particular, this implies that $\omega (1, C^U, C^L, 0) \le \min_{\mathcal{X} \in \mathcal{U}} \OPT (\pone (\mathcal{X}, C^L)) = \min_{\mathcal{X} \in \mathcal{U}} \max_{(y,z) \in \mathcal{L}(\mathcal{X})} p(y,z)$ i.e., $\omega (1, C^U, C^L, 0)$ is a lower bound for the bilevel packing problem. Preliminary computational experiments indicate that $\omega$ provides a highly accurate approximation of the bilevel problem for the considered dataset, with an average deviation of approximately $0.5\%$ from the optimal value and yielding an optimal solution in approximately $30\%$ of the instances.

\section{Extension to piecewise-defined contribution functions} \label{sec:Piecewise}
The preceding sections developed dynamic programming procedures for solving the lower-level problem and computing valid lower bounds under suitable curvature conditions on the variable contribution functions. We now show that the proposed framework can also accommodate piecewise-defined contribution functions that do not necessarily satisfy these conditions globally, by introducing an auxiliary-item reformulation.

When the variable contribution is piecewise-constant, no curvature assumption is required. Indeed, each piece can be represented by an auxiliary item. In any feasible solution, at most one auxiliary item corresponding to a given original item may be selected. This is similar to the idea used in Section 4 of the paper of~\cite{grobbenCoveringPackingMixedinteger2025}.  The variable contribution of each auxiliary item is set equal to the constant value on its segment, while its fixed contribution equals the original fixed contribution. The lower and upper bounds of the auxiliary item coincide with the endpoints of the corresponding segment. Consequently, at most one original or auxiliary item can take a value strictly between its bounds, preserving the structural characterization of optimal solutions established in Theorem~\ref{thm:nice-optimal}. The only modification required by the algorithms presented in the following sections is the addition of cardinality constraints ensuring that at most one auxiliary item is selected for each original item. Accounting for these $n$ binary states in the subsequent recursions increases the worst-case complexity by a factor of $2^n$. This reformulation extends to piecewise-defined variable contribution functions with finitely many pieces, provided that each piece satisfies the curvature condition required by Bauer's maximum principle. Specifically, each piece must be convex for maximization (or concave for minimization), whereas the original function need not satisfy this condition globally. Assuming that each piece is continuous over its respective interval and that the auxiliary-item reformulation preserves the original feasible solutions and objective function values, the structural characterization of Theorem~\ref{thm:nice-optimal} remains valid.

\begin{remark}
\label{prop:piecewise-constant}
For each $i\in[n]$, let
\(
\ell_i=a_{i,0}<a_{i,1}<\cdots<a_{i,m_i}=c_i
\)
be the integer breakpoints of the piecewise function
and suppose that the variable contribution
$v_i:[\ell_i,c_i]\cap\mathbb{Z}\to\mathbb{R}$
satisfies
\(
v_i(y_i)=g_{i,k}y_i,
\)
\(
y_i\in I_{i,k},
\)
for all \(k\in[m_i]\),
where $g_{i,k}\in\mathbb{R}$ and
\[
I_{i,k}=
\begin{cases}
\{a_{i,0},\ldots,a_{i,1}\}, & k=1,\\
\{a_{i,k-1}+1,\ldots,a_{i,k}\}, & k>1.
\end{cases}
\]
It holds that the lower-level problem admits an equivalent
auxiliary-item formulation in which each original
item $i$ is replaced by $m_i$ auxiliary items
$(i,k)$ with parameters
\[
\begin{aligned}
\ell_{i,k}&=
\begin{cases}
a_{i,0}, & k=1,\\
a_{i,k-1}+1, & k>1,
\end{cases}\\
c_{i,k}&=a_{i,k},\\
f_{i,k}&=f_i,\\
v_{i,k}(y_{i,k})&=g_{i,k}y_{i,k}.
\end{aligned}
\]
Additionally, a constraint is imposed to ensure that
at most one auxiliary item can be selected for each
original item.

The auxiliary-item formulation preserves
the feasible objective values and hence
the optimal value of the lower-level problem.
\end{remark}

More generally, this auxiliary-item construction suggests a way of handling nonlinearities that admit a finite piecewise representation: different regions of a nonlinear function can be encoded by separate items, with suitable constraints enforcing the selection of at most one region. This may allow the structural and algorithmic ideas developed here to extend beyond the curvature assumptions considered above. 

\section{P with a linear objective} \label{linear}
We now consider the special case in which the objective function is linear, that is, $v_i(y_i)=g_i y_i$ for $y_i \in [\ell_i, c_i]$ and $i\in[n]$. In this setting, the dynamic programming procedures introduced above can be accelerated by exploiting the structure of the lower-level problem.

For the linear objective, we assume that items are ordered as
\(
g_1 \ge g_2 \ge \ldots \ge g_n 
\)
with ties broken arbitrarily. This ordering is motivated by the structure of the lower-level problem (see Section~\ref{SubLL}), where the variable profit (or cost) determines whether an item is at its lower or upper bound. Alternative orderings are also possible but are not considered due to the substantial computational overhead associated with the loss of intermediate computational reuse, as discussed in Section~\ref{SubBT}.
\subsection{Speeding up the lower-level} \label{SubLL}
We refer to the lower-level problem as~$\textsc{p}^*_1$. The optimal solutions of $\textsc{p}^*_1$ can be characterized using the result of \citet{grobbenCoveringPackingMixedinteger2025}. 
Let $m =|\bar{\mathcal{X}}|$ with $\bar{\mathcal{X}} = [n]\setminus \mathcal{X} $. For each $k \in \bar{\mathcal{X}}$, define $L_{k} = \{ i \in \bar{\mathcal{X}} \setminus \{k\} : g_{i} < g_{k} \} \cup \{ i \in \bar{\mathcal{X}} \setminus \{k\} : g_{i} = g_{k} \text{ and } i > k\}$ and $C_{k} = \{ i \in \bar{\mathcal{X}} \setminus \{k\} : g_{i} > g_{k}\} \cup \{ i \in \bar{\mathcal{X}} \setminus \{k\} :  g_{i} = g_{k} \text{ and } i < k\}.$ Note that $\{L_{k}, C_{k}\}$ is a partition of $\bar{\mathcal{X}}\setminus\{k\}$ which only depends on the input instance, and can be easily computed in linear time. Theorem~\ref{thm:nice-optimal_linear}, based on Theorem 2.2 of~\cite{grobbenCoveringPackingMixedinteger2025}, characterizes the optimal solutions of~$\textsc{p}^*_1$, notably, the result remains valid even when $f$ and $g$ take negative values. Using Proposition 2.1 of \cite{grobbenCoveringPackingMixedinteger2025}, one may recognize and solve any instance with optimal value equal to zero in $\bigO(nm)$ time.
\begin{theorem} \label{thm:nice-optimal_linear}
    Let $I$ be an instance of~$\textsc{p}^*_1$.
    There exists a value $k \in \bar{\mathcal{X}}$ such that $I$ admits an optimal solution $(y,z) \in \R^{m} \times \{0,1\}^m$ where, 
    $z_{k}=1$, $y_{i}=\ell_{i}z_i$ for all $i\in L_{k}$ and~$y_{i}=c_{i}z_i$ for all $i\in C_{k}$.
\end{theorem}
Although~\cite{grobbenCoveringPackingMixedinteger2025}~consider~$\textsc{p}^*_1$~as a minimization problem with covering constraints, the same reasoning applies here with only minor modifications. The proof of Theorem~\ref{thm:nice-optimal_linear} is therefore omitted.

Theorem~\ref{thm:nice-optimal_linear} implies that an optimal solution contains at most one selected item whose quantity lies strictly between its lower and upper bounds. Once that item is identified, the quantities of all remaining selected items are determined by their position in the variable-contribution ordering. We exploit this property in a dynamic programming algorithm for $\textsc{p}^*_1$. Let $s^*_{\mathcal{X}}(i,C,b)$  denote the value of the corresponding subproblem, where $i$ is the current item index, $C$ is the available lower-level capacity and $b\in\{0,1\}$ records the status of the possible fractional item. The recursion is very similar to the recursion in Section~\ref{LL}. However, there are two main modifications. First, the nonlinear contributions $v_i(y_i)$ are replaced by the linear terms $g_i y_i$. Second, when $b=0$, only selecting an item at its lower bound preserves $b=0$, whereas selecting a larger value leads to $b=1$. When $b=1$, only the upper bound $c_i$ needs to be considered.

Although Theorem~\ref{LB_theorem} is established for $\omega$, its lower-bounding property extends to $\omega^*$. Indeed, since $\omega^*$ restricts the follower's choices in the maximization steps of the recursion, while leaving the leader's choices unchanged, it follows by monotonicity of the recursion that $\omega^*(i,c^U,c^L,b) \leq \omega(i,c^U,c^L,b).$ Consequently, $\omega^*$ also provides a valid lower bound.
\begin{comment}
    \[ 
s^*_\mathcal{X}(i,C,b) = 
\begin{cases}
-\infty & \text{ if $C < 0$,}\\
0 & \text{ else if $i = 0$,}\\
s^*_\mathcal{X}(i - 1,C,b) & \text{ else if $i \in \mathcal{X}$,} \\
\max \Bigg\{s^*_\mathcal{X}(i - 1,C, b), s^*_\mathcal{X}(i - 1,C - c_i ,b) + f_i + g_i c_i\Bigg\} & \text{ else if $\ell_i = c_i$,}\\
\max \Bigg\{s^*_\mathcal{X}(i - 1,C, 0), s^*_\mathcal{X}(i - 1,C - \ell_i ,0) + f_i + g_i \ell_i, & \text{ else if $b = 0$,}\\
\phantom{\max \Bigg\{} \max_{y \in [\ell_i + 1, c_i]} \{s^*_\mathcal{X}(i - 1,C - y, 1) + f_i + g_i y\} \Bigg\} &  \\
\max \{s^*_\mathcal{X}(i - 1,C, 1), s^*_\mathcal{X}(i - 1,C - c_i, 1) + f_i + g_i c_i \} & \text{otherwise.}
\end{cases}\]
\end{comment}

This recursion yields a speedup because, after the possible fractional item has been identified, the variable-contribution ordering determines whether every other selected item must be placed at its lower or upper bound.

\subsection{Speeding up the computation of $\omega$} \label{SubBT}
We next apply the same structural property to the computation of $\omega$. As in Subsection~\ref{SubLL}, the dynamic program uses Theorem~\ref{thm:nice-optimal_linear} to distinguish between items selected at their upper bounds, the possible item selected at a fractional quantity and items selected at their lower bounds. Let $\omega^*(i,c^U,c^L,b)$ denote the value of the subproblem beginning at item $i$, where $c^U$ and $c^L$ are the remaining upper- and lower-level capacities, respectively, and $b\in\{0,1\}$ records the status of the possible fractional item. The recursion is similar to the recursion in Section~\ref{BT}. Once again, there are two main modifications. First, the nonlinear contributions $v_i(y_i)$ are replaced by the linear terms $g_i y_i$. Second, when $b=0$, only selecting an item at its upper bound preserves $b=0$, whereas selecting a lower value leads to $b=1$. When $b=1$, only the lower bound $\ell_i$ needs to be considered.
\begin{comment}
    \[\omega^*(i, c^U, c^L, b) =\]
\[ 
\begin{cases}
\infty & \text{ if $c^U < 0$,}\\
-\infty & \text{ else if $c^L < 0$,} \\
0 & \text{ else if $i > n$,} \\
\min \Bigg\{ \omega^*(i + 1, c^U - w_i, c^L, b), \max \bigg\{\omega^*(i + 1, c^U, c^L, b), & \text{ else if $\ell_i = c_i$,}\\
\phantom{\min \Bigg\{} \omega^*(i + 1, c^U, c^L - c_i, b) + f_i + g_i c_i \bigg\} \Bigg\} &   \\
\min \Bigg\{ \omega^*(i + 1, c^U - w_i, c^L, 0), \max \bigg\{\omega^*(i + 1, c^U, c^L, 0), & \text{ else if $b = 0$,}\\
\phantom{\min \Bigg\{} \omega^*(i + 1, c^U, c^L - c_i, 0) + f_i + g_i c_i, &   \\
\phantom{\min \Bigg\{}  \max_{y \in [\ell_i, c_i - 1]} \left\{\omega^*(i + 1, c^U, c^L - y, 1) + f_i + g_i y \right\} \bigg\} \Bigg\} &   \\
\min \Bigg\{ \omega^*(i + 1, c^U - w_i, c^L, 1), & \text{ otherwise.} \\
\phantom{\min \Bigg\{}\max \left\{\omega^*(i + 1, c^U, c^L, 1), \omega^*(i + 1, c^U, c^L - \ell_i, 1) + f_i + g_i \ell_i \right\} \Bigg\}  &  
\end{cases}\]
\end{comment}
As in the lower-level dynamic program, the speedup follows from the fact that the ordering determines the bound at which each item must be selected once the possible fractional item has been identified.

As stated in the beginning of Section~\ref{linear}, the items are ordered according to the variable-profit structure. Alternative orderings could also be considered, for example based on adjusted profits such as $\rho$, on solutions of the lower-level problem in isolation or on other problem-specific metrics. However, using an ordering different from the variable profit incurs a substantial computational overhead, since the reuse of intermediate calculations described in Sections~\ref{SubLL} and~\ref{SubBT} is no longer possible. In such cases, preserving a comparable level of computational reuse requires explicitly tracking the fractional variable, which increases the computational complexity of both procedures in Sections~\ref{SubLL} and~\ref{SubBT} by a factor of $n$. For this reason, we restrict attention to the ordering defined above.

\section{Computational results} \label{Comp. Results}
This section presents the computational evaluation of the proposed combinatorial branch-and-bound algorithm (hereafter referred to as BnB). Since no benchmark instances or specialized exact algorithms currently exist for the nonlinear problems considered in this paper, the computational study begins with the linear case. This enables a direct comparison with two general-purpose bilevel solvers: the algorithm of \citet{fischettiNewGeneralPurposeAlgorithm2017} (hereafter referred to as General Solver) and MibS~\citep{tahernejadBranchandcutAlgorithmMixed2020}. Subsequently, the quality of the initial heuristic solution is evaluated, followed by an analysis of the scalability of BnB as the number of items $n$ increases. Finally, the broader applicability of the proposed algorithm is demonstrated through computational experiments with quadratic and logarithmic objective functions, illustrating that the capability of the algorithm extends beyond the linear setting.
\subsection{Benchmark instances} \label{sec:instances}
The instances are generated based on the instances from~\cite{weningerFastCombinatorialAlgorithm2025}, who study the bilevel knapsack problem with interdiction constraints. Following their notation, $w_i^U$ denotes the weight (interdiction cost) of item $i$ in the leader's knapsack, $w_i^L$ its weight in the follower's knapsack, and $p_i$ its profit for the follower. This computational study uses 650 of their instances with $n \in \{10,25,50,100\}$, INS $\in \{0.5,1,1.5, $ $2,2.5,3,3.5,4,4.5,5\}$ and $R \in \{10,25,50,100,1000\}$. As in~\cite{weningerFastCombinatorialAlgorithm2025}, all item parameters $w_i^U$, $w_i^L$, and $p_i$ are drawn uniformly from $[R]$, while the follower capacity is set to $C^L = \left\lfloor \frac{\text{INS}}{11}\sum_{i=1}^n w_i^L \right\rfloor$ and the leader capacity is selected from $[C^L-10,C^L+10]$.

These instances are not directly applicable to the problem considered in this work, as additional parameters are required. Specifically, we divide the item profit $p_i$ introduced above and divide it between the variable and fixed component such that $f_i = 10 p_i/2$ and $g_i = 10 p_i/(2w_i^L)$. Note that to enhance the differences between variable costs and fixed costs, the profits are first multiplied by 10. Furthermore, the lower-level weight is used as the middle of the interval where the lower bound $\ell_i = w_i^L/2$, while the corresponding upper bound $c_i = w_i^L + w_i^L/2$ for all $i \in [n]$.

\subsection{Implementation details}
The implementation of BnB is publicly available\footnote{\texttt{https://github.com/kobegrob/Bilevel-BnB}}. 
The repository also includes the complete set of experimental results and the scripts required to reproduce them. The codebase is written in C++ and executed on a Linux machine with an Intel Core i7-4790 and 8GB of RAM. The General Solver, MiBs and BnB are executed in the same computational environment.

In the implementation, the dynamic programming recursions presented in Sections~\ref{BnB}~-~\ref{linear} are strengthened by eliminating redundant states. Let $U_i= c([i])$ denote the total capacity contribution of the items that remain to be processed in the recursion of $s_{\mathcal X}$ (equivalently, the sum of the upper bounds of the remaining items). Since no feasible continuation can consume more than $U_i$ units of capacity, every occurrence of the remaining lower-level capacity $C$ may be replaced by $\widehat C=\min\{C,U_i\},$ without affecting the value of the recursion. Moreover, whenever a partial quantity $y$ is considered, its feasible domain can be tightened from $y \in [\ell_i, c_i]$ to $y \in [\ell_i, \min\{c_i,\widehat C\}]$.

The same reductions can be applied to the computation of $\omega$. Let
\(
U_i=c([i,n]),\) and 
\(
W_i=w([i,n]),
\)
where $U_i$ is the total remaining capacity that can be filled in the lower-level and $W_i$ is the total remaining interdiction weight. The lower-level state is replaced by $\widehat c^{L}=\min\{c^L,U_i\},$ and the admissible values of $y$ become $y \in [\ell_i, \min\{c_i,\widehat c^{L}\}].$
Similarly, the upper-level capacity state is tightened to $\widehat c^{U}=\min\{c^U,W_i\},$ since the remaining items cannot consume more than $W_i$ units of interdiction capacity.These reductions remove redundant dynamic programming states while preserving optimality. 

\subsection{Computational results on the linear objective} \label{sct: results}
The results of the 650 instances are summarized in Table~\ref{tab:literature-grouped-n}, grouped by the number of items $n$. Experiments were conducted with a time limit of 1 hour (3600 seconds) for each instance. For each instance group, we report:
\begin{itemize}
    \item the number of instances solved to optimality (Opt),
    \item the number of instances for which the method achieved a strictly better runtime than the other approaches (Best),
    \item the average wall-clock time in seconds (Avg), 
    \item the maximum wall-clock time in seconds (Max),
    \item the average number of subproblems explored (Nodes) and
    \item the average final optimality gap (GAP), defined as
    $100 \cdot (ub-lb)/ub$, where $ub$ and $lb$ denote the final upper and lower bounds on the optimal value, respectively, with zero gaps included in the average.
\end{itemize}
Overall, BnB outperforms the benchmark methods on 541 of the 650 test instances. The computational results for MiBs are deferred to Appendix~\ref{AP: Tables MiBs}, as the solver already reaches the one-hour time limit on the relatively small instances with $n=25$. Consequently, MiBs is not evaluated on larger instances, where its performance is expected to deteriorate further.

For the General Solver of~\cite{fischettiNewGeneralPurposeAlgorithm2017}, we use setting 4 throughout the experiments, following the recommendation of the original paper, except for instances with $n=100$. For these larger instances, setting 4 becomes ineffective, whereas setting 1, despite generally performing worse on smaller instances, yields superior computational performance and is therefore used instead.

\begin{comment}
    Finally, note that the General Solver assumes that continuous upper-level variables do not appear in the lower-level problem. In our formulation, however, the variables $y \in \mathbb{R}^{n}$ appear both in the upper-level objective and in the lower-level constraints. Since all problem parameters are integer-valued, every optimal solution satisfies $y \in \mathbb{Z}^{n}$. Consequently, the variables $y$ can be treated as integer variables when applying the General Solver, allowing the solver to be used without altering the optimal solution.
\end{comment}
Overall, BnB outperforms the benchmark methods on all 650 test instances. The computational results for MiBs are deferred to Appendix~\ref{AP: Tables MiBs}, as the solver already reaches the one-hour time limit on the relatively small instances with $n=25$. Consequently, MiBs is not evaluated on larger instances, where its performance is expected to deteriorate further.

For the General Solver of~\cite{fischettiNewGeneralPurposeAlgorithm2017}, we use setting 4 throughout the experiments, following the recommendation of the original paper, except for instances with $n=100$. For these larger instances, setting 4 becomes ineffective, whereas setting 1, despite generally performing worse on smaller instances, yields superior computational performance and is therefore used instead.

The aggregated results in Table~\ref{tab:literature-grouped-n} demonstrate that BnB consistently outperforms the General Solver across all instance sizes. In particular, BnB solves all 650 instances to optimality, with an average computation time of less than three seconds for each instance size. While both approaches perform well for $n=10$, the performance difference becomes increasingly pronounced as $n$ increases. For $n=25$, BnB solves all instances in less than three seconds, whereas the General Solver fails to solve three instances within the time limit. For $n=50$ and $n=100$, the General Solver solves only 28 and 7 of the 75 instances to optimality, respectively, with average final optimality gaps of 28.86\% and 84.71\%.

For instances with $n \leq 50$, BnB explores substantially fewer nodes on average than the General Solver. Interestingly, for $n=100$, BnB explores considerably more nodes on average, yet requires only a fraction of the computation time. This suggests that the computational advantage of BnB stems not only from its ability to reduce the search space but also from the efficiency with which individual nodes are processed.

In summary, BnB substantially outperforms the General Solver on the considered benchmark instances, with its advantage becoming more pronounced as the problem size increases. Even for instances with $n=100$, BnB achieves an average computation time of only 2.23 seconds and solves all 
instances to optimality in less than 95 seconds.
\begin{table}[H]
\centering
\small
\caption{Results grouped by $n$}
\label{tab:literature-grouped-n}
\setlength{\tabcolsep}{4pt}
\renewcommand{\arraystretch}{1.15}
\begin{tabular}{l r r r r r r r r r r r r r}
\toprule
$n$ & Num & \multicolumn{6}{c}{BnB} & \multicolumn{6}{c}{General Solver}\\
\cmidrule(lr){3-8} \cmidrule(lr){9-14} 
      &     & Opt & Best & Avg & Max & Nodes & GAP & Opt & Best & Avg & Max & Nodes & GAP\\
\midrule
10          & 250 & 250 & \textbf{250} & 0.01    & 0.01 & 21 & 0\% & 250 & 0 & 0.24   & 0.69 & 64 & 0\% \\
25       & 250  & 250  & \textbf{250} & 0.09 & 2.83 & 617 & 0 \% & 247  & 0  & 170.40   & 3600 & 17855 & 0.06 \%\\
50     & 75  & 75  & \textbf{75} & 0.07  & 0.71 & 4705 & 0\%  & 28  & 0  & 2375.26   & 3600 & 96269 & 28.86 \% \\
100   & 75  & 75  & \textbf{75} & 2.23   & 94.92 & 490794 & 0\%  & 7  & 0  & 3348.70   & 3600 &  130905 & 84.71 \% \\
\bottomrule
\end{tabular}
\end{table}

\subsubsection{Quality of the initial heuristic solution}
We next evaluate the quality of the initial heuristic solution presented in Section~\ref{Greedy} by comparing it to the optimal value of the bilevel problem. 
\begin{comment}
The results are summarized in Table~\ref{tab: heuristic}, considering only instances solved to optimality. For each problem size, we report:
\begin{itemize}
\item the number of instances considered (Num),
\item the average optimality gap (\% GAP), defined as
$100 \cdot (p^H - p^*)/p^*$, where $p^*$ and $p^H$ denote
the optimal value and the upper bound obtained
by the heuristic, respectively,
\item the number of instances for which the heuristic attains an optimal solution (Optimum),
\item the maximum observed gap (MAX GAP) and
\item the average gap among instances for which the heuristic is not optimal (GAP of non-optimal).
\end{itemize}
\end{comment}
The results indicate that the initial heuristic provides high-quality solutions overall. Across all tested problem sizes, the average optimality gap remains close to $3\%$. Furthermore, for smaller instances, the heuristic frequently identifies an optimal solution, achieving optimality in 140 out of 250 instances for $n=10$ and 88 out of 250 instances for $n=25$.

Nevertheless, the heuristic does not guarantee a good approximation. This is reflected in the relatively large maximum gaps observed for some instances, reaching up to $89.92\%$ for $n=10$. Despite these outliers, the consistently low average gaps suggest that the profit function from Section~\ref{Greedy}~generally provides a good approximation of lower-level behavior.

\begin{comment}
    \begin{table}[H]
\centering
\caption{Quality of initial heuristic solution}
\label{tab: heuristic}
\setlength{\tabcolsep}{10pt}
\renewcommand{\arraystretch}{1.15}
\begin{tabular}{l r r r r r}
\toprule
n & Num & \% GAP & Optimum & MAX GAP & GAP of non-optimal \\
\midrule
10          & 250 & 3.03\% & 140 & 89.92\% & 6.90\%\\
25          & 248 & 3.26\%  & 88 & 79.12\% & 5.06\%\\
50          & 75 & 3.24\%  & 10 & 12.89\% & 3.74\%\\
100          & 71 & 3.12\%  & 8 & 14.83\% & 3.51\%\\
\bottomrule
\end{tabular}
\end{table}
\end{comment}

\subsubsection{Scalability limits of BnB}
The previous results demonstrate that general-purpose solvers are effectively limited to instances with up to $n = 50$. In this section, we investigate the scalability of BnB.

To identify the practical limits of the BnB approach, we consider instances characterized by $n \in \{100, 200, 300\}$, $INS \in \{0.5, 1, 1.5, 2, 2.5, 3, 3.5, 4, 4.5, 5\}$ and $R \in \{10, 25\}$. These instances are generated using the same procedure as described in Section~\ref{sec:instances}. The corresponding results are reported in Table~\ref{tab:BnB-n}.
The results demonstrate that BnB scales substantially beyond the capabilities of the general-purpose bilevel solver considered in the previous experiments. All instances with $n \leq 200$ are solved to optimality well within the one-hour time limit. For $n=200$, the average computation time remains relatively low at 13.81 seconds, with a maximum of 202.62 seconds. For $n=300$, BnB still solves 75\% of the instances to optimality, with an average computation time of 1086.80 seconds and an average final optimality gap of only 0.50\% across all instances.

As expected, both the computation time and the number of explored branch-and-bound nodes increase rapidly with the problem size. In particular, the average number of explored nodes increases by approximately two orders of magnitude when $n$ increases from 100 to 200 and by a further factor of 52 when $n$ increases from 200 to 300. These results suggest that, despite its effectiveness for smaller instances, $n=300$ approaches the practical scalability limit of the proposed approach for the considered benchmark instances under the one-hour time limit.
\begin{table}[H]
\centering
\caption{Scalability limits of BnB}
\label{tab:BnB-n}
\setlength{\tabcolsep}{10pt}
\renewcommand{\arraystretch}{1.15}
\begin{tabular}{l r r r r r r}
\toprule
n & Num & \multicolumn{5}{c}{BnB} \\
\cmidrule(lr){3-7} 
      &     & Opt & Avg & Max & Nodes & GAP\\
\midrule
100          & 20 & 20 & 0.26 & 0.76 & 12370 & 0\% \\
200          & 20 & 20 & 13.81 & 202.62 & 1653130 & 0 \% \\
300          & 20 & 15 & 1086.80 & 3600 & 86446674 & 0.50\% \\
\bottomrule
\end{tabular}
\end{table}

\subsection{Computational results on nonlinear objectives} \label{non-linear_results}
\subsubsection{Quadratic}
Suppose that the variable profit is itself a function of the decision variable $y$, i.e., $v_i(y_i) = g_i \cdot y_i^2$ yielding a quadratic (and convex) objective function. Such a profit function may arise in applications exhibiting economies of scale. To evaluate this extension, a set of computational experiments is conducted, with the results reported in Table~\ref{tab: quadratic}. Comparing these results to those in Table~\ref{tab:literature-grouped-n}, we observe that the quadratic instances are significantly more challenging, requiring more computation time for the instances that can be solved to optimality with $n = 10$ and $n= 25$. Nevertheless, a substantial number of these small instances remain solvable within reasonable time limits. 

The computational behavior changes markedly as the problem size increases. While many small instances remain tractable, the branch-and-bound algorithm rarely reaches optimality within the time limit for larger instances. The large search trees observed in Table~\ref{tab: quadratic} suggest that the relaxation $\omega$, originally designed for linear objectives, becomes significantly less informative in the quadratic setting. The resulting weaker pruning causes a substantial increase in the size of the search tree and, consequently, a pronounced deterioration in computational performance.

To address the weaker lower bound, we propose a strengthened relaxation that modifies the dynamic program to allow the upper level to make simultaneous decisions on pairs of items, rather than processing one item at a time. Importantly, this modification leaves the correctness results of Lemmas~\ref{2.3} and Theorem~\ref{LB_theorem} unchanged. The stronger relaxation increases the computational cost of evaluating each state and therefore is not expected to improve performance universally.

The computational results for the quadratic objective function are also reported in Table~\ref{tab: quadratic}. The stronger relaxation consistently improves pruning effectiveness, substantially reducing the number of explored subproblems across all instance sizes. For $n=50$ and $n=100$, the average running times decrease by approximately $78\%$ and $48\%$. Consequently, substantially more instances are solved to optimality. For the smaller instances ($n=10$ and $n=25$), the average running times remain virtually unchanged despite a substantial reduction in the number of explored subproblems. This suggests that the additional computational effort required to evaluate the stronger relaxation largely offsets the gains from improved pruning for these instances. The benefits of the stronger relaxation thus become more pronounced as the problem size increases.

Overall, the computational study demonstrates that the proposed combinatorial algorithm can successfully accommodate nonlinear objective functions. Although quadratic objectives substantially weaken the original relaxation, this loss in performance can largely be recovered through a stronger lower bound. More importantly, unlike existing exact bilevel solvers, the proposed algorithm is able to handle nonlinear objectives.
\begin{table}[tb]
\centering
\small
\caption{Scalability limits of quadratic objective with and without the stronger lower bound}
\label{tab: quadratic}
\setlength{\tabcolsep}{10pt}
\renewcommand{\arraystretch}{1.15}
\begin{tabular}{l r r r r r r r r r}
\toprule
$n$ & Num & \multicolumn{4}{c}{BnB} & \multicolumn{4}{c}{BnB with stronger lower bound}\\
\cmidrule(lr){3-6} \cmidrule(lr){7-10}
      &     & Opt & Avg & Nodes & GAP & Opt & Avg & Nodes & GAP\\
\midrule
10          & 250 & 250 & 0.01  & 82 & 0\% & 250 & 0.01  & 37    & 0\%\\
25          & 250 & 250 & 19.33  & 48724 & 0\% & 250 & 19.35  & 10705 & 0\%\\
50          & 75 & 63 & 786.84  & 168443471 & 1.00\% & 74 & 173.98  & 34017409 & 0.05\%\\
100          & 75 & 19 & 2783.14  & 474103222 & 5.09\% & 47 & 1437.32  & 212982895 & 0.99\%\\
\bottomrule
\end{tabular}
\end{table}
\subsubsection{Logarithmic}
To verify the results, another nonlinear objective function is considered. Suppose again that the variable profit is itself a function of the decision variable $y$, i.e., $v_i(y_i) = g_i \cdot \log(y_i) \cdot y_i$ which creates a convex term in the objective function. Such a profit structure may arise in applications that exhibit economies of scale, although with diminishing marginal gains compared to the quadratic objective function considered previously. To evaluate this nonlinear function, the same set of computational experiments was conducted, with the results reported in Table~\ref{tab: Logarithmic}. Relative to the linear benchmark in Table~\ref{tab:literature-grouped-n}, the logarithmic objective results in a significant increase in computational effort. Nevertheless, the overall scalability remains comparable to the linear case, with nearly all instances still being solved within the prescribed time limit. Compared with the quadratic objective, the logarithmic objective yields smaller search trees, indicating that the relaxation $\omega$ remains substantially tighter. One possible explanation is that the variable component accounts for a larger proportion of the total objective function value in the quadratic case than in the logarithmic case. This comparison suggests that the effectiveness of the proposed lower bound depends strongly on the curvature of the objective function. While certain nonlinear objectives significantly weaken the relaxation, others preserve most of its pruning power, allowing the branch-and-bound algorithm to retain performance comparable to the linear case. 

For completeness, we also apply the stronger lower bound from Section~\ref{non-linear_results} to the logarithmic objective, with the corresponding results reported in 
Table~\ref{tab: Logarithmic}. Although the stronger lower bound consistently reduces the number of explored subproblems, its impact on execution times varies with the instance size. For smaller instances ($n \leq 25$), the additional computational cost of evaluating $\omega$ outweighs the pruning gains, resulting in longer execution times. For $n=50$, however, the stronger lower bound reduces the average execution time by approximately $49\%$ and the number of explored nodes by approximately $61\%$. For $n=100$, both approaches exhibit similar average execution times, although the stronger lower bound solves one additional instance to optimality. These results suggest that the stronger lower bound becomes more beneficial as the instance size increases, although the reduction in the number of explored subproblems does not necessarily translate into a proportional reduction in execution time.
\begin{table}[tb]
\centering
\small
\caption{Scalability limits of logarithmic objective with and without the stronger lower bound}
\label{tab: Logarithmic}
\setlength{\tabcolsep}{10pt}
\renewcommand{\arraystretch}{1.15}
\begin{tabular}{l r r r r r r r r r}
\toprule
$n$ & Num & \multicolumn{4}{c}{BnB} & \multicolumn{4}{c}{BnB with stronger lower bound}\\
\cmidrule(lr){3-6} \cmidrule(lr){7-10}
      &     & Opt & Avg & Nodes & GAP & Opt & Avg & Nodes & GAP\\
\midrule
10          & 250 & 250 & 0.01  & 30 & 0\% & 250 & 0.02  & 25    & 0\%\\
25          & 250 & 250 & 10.94  & 1461 & 0\% & 250 & 109.23  & 382 & 0\%\\
50          & 75 & 74 & 115.66  & 20574466 & 0.09\% & 74 & 59.11  & 8012676 & 0.02\%\\
100          & 75 & 71 & 249.06  & 27056850 & 0.32\% & 72 & 246.02  & 19100734 & 0.34\%\\
\bottomrule
\end{tabular}
\end{table}

\section{Conclusion} \label{Conclusion}

This paper presents a generalization of the combinatorial branch-and-bound algorithm by \cite{weningerFastCombinatorialAlgorithm2025} for solving bilevel mixed-integer packing problems with nonlinear objective functions and interdiction constraints. The proposed algorithm exploits the structural properties of the lower-level problem to develop efficient dynamic programming procedures for both solving the follower's optimization problem and computing strong lower bounds within the branch-and-bound algorithm. The computational experiments demonstrate the effectiveness of the proposed approach. The experiments further show that the stronger lower-bound relaxation can substantially reduce the search tree on difficult instances, although its higher computational cost makes it advantageous primarily when subproblem exploration becomes the dominant bottleneck.

Several directions for future research remain. First, it would be valuable to characterize more precisely the classes of nonlinear objective functions for which an optimal solution is guaranteed to exist at an extreme point, as such functions can be accommodated within our approach. A natural extension is to consider mixed-integer packing problems at both the upper and lower levels, further increasing the modeling capabilities of the algorithm. Another promising direction is the extension of the lower-level problem to fixed-dimensional mixed-integer packing problems with assignment-type constraints, for which the structural properties and dynamic programming algorithm developed in this paper are expected to remain applicable. It would also be interesting to investigate approximation algorithms for these more general packing interdiction problems. The approximation algorithm of~\citet{weningerSimple$2+e$approximationKnapsack2026} can possibly extend to this setting, although establishing the corresponding approximation guarantees requires further analysis. Finally, the computational results suggest that adaptive strategies capable of dynamically selecting between alternative lower-bound computations could further improve performance, particularly for challenging nonlinear objective functions.
\section*{Acknowledgments}
This research was supported by Internal Funds KU Leuven (Grant C14/22/026). 
P.~Moura was partially supported by CNPq-Brazil (Grant 404779/2025-5) and AIC-FAEPEX-Unicamp (Grant 3295/26).
The authors would like to thank Jannik Matuschke and Francisco Saldanha-da-Gama for their helpful comments and suggestions, which contributed to improving the manuscript.

\bibliography{WP2}
\newpage
\appendix
\section{Appendix}
\subsection{Results of MiBs} \label{AP: Tables MiBs}
\begin{table}[H]
\centering
\small
\caption{Results grouped by n for MiBs}
\setlength{\tabcolsep}{4pt}
\renewcommand{\arraystretch}{1.15}
\begin{tabular}{l r r r r r r r}
\toprule
n & Num &  \multicolumn{6}{c}{MiBs}\\
\cmidrule(lr){3-8} 
      &     & Opt & Best & Avg & Max & Nodes & GAP\\
\midrule
10          & 250 & 250 & 0 & 0.24   & 1.03 & 252 & 0 \% \\
25       & 250  &  29 & 0 & 1745.91   & 3600 & 908709 & 36.17\% \\
\bottomrule
\end{tabular}
\end{table}
\begin{comment}

\begin{table}[H]
\centering
\small
\caption{Results grouped by knapsack size for $n=10$ for MiBs}
\setlength{\tabcolsep}{4pt}
\renewcommand{\arraystretch}{1.15}
\begin{tabular}{l r r r r r r r}
\toprule
$C^L$ and $C^U$ & Num & \multicolumn{6}{c}{MiBs}\\
\cmidrule(lr){3-8}
      &     & Opt & Best & Avg & Max & Nodes & GAP \\
\midrule
1 - 750    &200      & 200 & 1 & 0.24   & 1.03 & 253 & 0\%\\
750-2000  &40     & 40 & 22 & 0.23   & 0.99 & 179 & 0\%\\
2000-5000  &10   & 10 & 7 & 0.34   & 0.38& 530 & 0\%\\
\bottomrule
\end{tabular}
\end{table}
\begin{table}[H]
\centering
\small
\caption{Results grouped by knapsack size for $n=25$ for MiBs}
\setlength{\tabcolsep}{4pt}
\renewcommand{\arraystretch}{1.15}
\begin{tabular}{l r r r r r r r}
\toprule
$C^L$ and $C^U$ & Num & \multicolumn{6}{c}{MiBs}\\
\cmidrule(lr){3-8} 
      &     & Opt & Best & Avg & Max & Nodes & GAP\\
\midrule
1 - 750          & 200  & 29 & 0 & 3164.29   & 3600 & 908709 & 36.17\%\\
\bottomrule
\end{tabular}
\end{table}
\end{comment}

\end{document}